\documentclass[11pt, a4paper]{amsart}
\usepackage{amsmath}
\usepackage{epsfig}  
\usepackage{verbatim}  
\usepackage{tabularx}
\usepackage{epic, eepic}
\usepackage{xcolor}
\usepackage{lineno}
\usepackage{amssymb,latexsym,amscd,amsmath,amsfonts,enumerate,supertabular}
\usepackage{subfigure}
\usepackage{longtable}
\usepackage[foot]{amsaddr}
\newtheorem{theorem}{Theorem}[section]
\newtheorem{lemma}[theorem]{Lemma}

\newtheorem{proposition}[theorem]{Proposition}
\theoremstyle{definition}

\newtheorem{remark}[theorem]{Remark}

\usepackage{amsmath}
\usepackage{amssymb}
\usepackage{amsfonts}
\usepackage{latexsym}
\usepackage{graphicx}
\usepackage{booktabs}
\usepackage{tabularx}
\usepackage{enumerate}
\usepackage{xcolor}
\usepackage{lineno}
\usepackage[foot]{amsaddr}

\newcommand{\R}{\mathbb{R}}
\newcommand{\wh}{\overline h}
\newcommand{\gridd}{\omega_{\wh}}

\newcommand{\ninf}[1]{\left\|#1\right\|_{\infty}}
\newcommand{\nh}[1]{\left\|#1\right\|_{\wh}}

\DeclareMathOperator{\erfi}{erfi}

\begin{document}
%
%
%
%
%
%
\title[Eighth-order method for nonlinear
		Fredholm--Volterra equations]{An eighth-order numerical method for solving
		second-order nonlinear Fredholm--Volterra
		integro-differential equations}
\author[Q.A Dang]{Quang A Dang }
\address{Thai Nguyen University of Information and Communication Technology, Thai Nguyen, Viet Nam}
\email{dqa@ictu.edu.vn}
\author[T.H. Nguyen]{Thanh Huong Nguyen $^*$}
\address{TNU -- University of Sciences, Thai Nguyen, Viet Nam}
\email{nguyenthanhhuong2806@gmail.com}
\author[V.Q. Vu]{Vinh Quang Vu}
\address{Thai Nguyen University of Information and Communication Technology, Thai Nguyen, Viet Nam}
\email{vvquang@ictu.edu.vn}
\author[T.H.H. Nguyen]{Thi Thu Ha Nguyen}
\address{University of Transport Technology, 54, Trieu Khuc, Thanh Liet, Ha Noi, Viet Nam}
\email{hantt@utt.edu.vn}
\thanks{$^*$Corresponding author.}
	
	
	
	\begin{abstract}
		
		We develop an eighth-order numerical method for two-point boundary value problems involving second-order nonlinear Fredholm--Volterra integro-differential equations. The right-hand side may depend nonlinearly on the unknown function, its first derivative, and Fredholm and Volterra integral terms. First, using the Green function of the associated linear boundary value problem, we reduce the original problem to a fixed-point equation for the second derivative of the unknown function. Sufficient conditions for the existence and uniqueness of a solution, as well as the convergence of a continuous iterative method, are established. Next, we construct a discrete iterative method by applying corrected Euler--Maclaurin quadrature rules to the integral operators arising in the continuous iteration. Particular attention is paid to the discontinuity of the derivative of the Green function and to the Volterra integral with a variable upper limit. Under appropriate regularity assumptions, we derive eighth-order error estimates for the approximate solution and its first derivative, distinguishing the iteration error from the discretization error. Numerical results for several test problems are presented and compared with those reported in the literature.
%
%
		
	\end{abstract}
	
	\maketitle
	\section{Introduction}
	\label{sec:introduction}
	
	In this paper we are concerned with the numerical solution
	of the following two-point boundary value problem for a
	second-order nonlinear Fredholm--Volterra
	integro-differential equation:
	\begin{equation}\label{eq:problem}
		\left\{
		\begin{aligned}
			u''(x)={}&f\bigg(
			x,u(x),u'(x),
			\int_0^1 K_1(x,t)g(u(t))\,dt,
			\\
			&\hspace{31mm}
			\int_0^x K_2(x,t)h(u(t))\,dt
			\bigg),\quad 0<x<1,
			\\
			u(0)={}&a_0,\qquad u(1)=a_1,
		\end{aligned}
		\right.
	\end{equation}
	where $a_0$ and $a_1$ are given real numbers,
	$f:[0,1]\times\R^4\to\R$,
	$g,h:\R\to\R$ and
	$K_1:[0,1]\times[0,1]\to\R$ and
	$K_2:\Delta\to\R$, where
	$\Delta=\{(x,t):0\leq t\leq x\leq1\}$,
	are given continuous functions satisfying certain  additional conditions to
	be specified later.
	
	The first integral on the right-hand side of
	\eqref{eq:problem} is of Fredholm type, whereas the
	second one is of Volterra type. Problem
	\eqref{eq:problem} includes, as particular cases,
	boundary value problems for nonlinear Fredholm and
	Volterra integro-differential equations. Moreover,
	it allows nonlinear interactions between the two
	integral terms, the unknown function and its first
	derivative.
	
	Integro-differential equations arise in mathematical
	models involving both local and nonlocal effects.
	Boundary value problems for such equations have been
	studied from different points of view. In particular,
	the existence of solutions, the construction of
	iterative methods and the numerical approximation of
	solutions have attracted considerable attention
	(see, for example,
	\cite{Agarwal1983,LizNieto1996,Brunner1973,AlMdallal2011,Atshan2018} and the references therein).
	
	For the numerical solution of Fredholm
	integro-differential equations, various methods have
	been proposed. Among them are compact finite difference
	methods \cite{Zhao2006,Amiri2024}, spline methods
	\cite{Pittaluga2009,Tahernezhad2020}, Galerkin methods
	\cite{Chen2019} and projection methods
	\cite{Mandal2023}.
	
	In particular, Zhao and Corless \cite{Zhao2006}
	considered boundary value problems for
	integro-differential equations of the form
	\begin{equation*}
		\left\{
		\begin{aligned}
			u''(x)&=f(x,u(x))
			+\int_a^b K(x,t)u(t)\,dt,
			\quad a<x<b,
			\\
			u(a)&=c_0,\qquad u(b)=c_1.
		\end{aligned}
		\right.
	\end{equation*}
	Using compact finite difference approximations, they
	constructed a numerical method of fifth-order accuracy.
	
	Amiri and Hajipour \cite{Amiri2024} studied the problem
	\begin{equation*}
		\left\{
		\begin{aligned}
			u''(x)+p(x)u'(x)+q(x)u(x)
			={}&f_0(x)			
			+\int_0^1K(x,t)\gamma(u(t))\,dt, \,0<x<1,
			\\
			u(0)={}&c_0,\qquad u(1)=c_1.
		\end{aligned}
		\right.
	\end{equation*}
	They proposed a compact discretization of fourth-order
	accuracy for this problem.
	
	For nonlinear Volterra--Fredholm integro-differential
	equations, Atshan and Hamoud \cite{Atshan2018}
	considered a class of problems of the form
	\begin{equation*}
		\left\{
		\begin{aligned}
			u''(x)&+\int_0^x K(x,t)F(u(t))\,dt
			\\
			&+\int_0^1 K^*(x,t)F^*(u(t))\,dt
			+f_0(x)=0, \quad 0<x<1,
			\\
			u(0)&=u_0,\qquad u(1)=u_1.
		\end{aligned}
		\right.
	\end{equation*}
	Under monotonicity assumptions on the nonlinear
	functions and nonnegativity assumptions on the kernels,
	the authors constructed sequences of lower and upper
	solutions. Their approach requires the construction
	of an initial pair of ordered lower and upper solutions.
	
	Very recently, Agrawal et al.~\cite{Agrawal2026}
	investigated the numerical solution of the following
	second-order nonlinear Fredholm--Volterra
	integro-differential equation:
	\begin{equation*}
		\left\{
		\begin{aligned}
			u''(x)={}&f_0(x)
			+\int_0^xK_1(x,t)\psi_1(t,u(t))\,dt
			\\
			&+\int_0^1K_2(x,t)\psi_2(t,u(t))\,dt, \quad 0<x<1,
			\\
			u(0)={}&a_0,\qquad u(1)=a_1.
		\end{aligned}
		\right.
	\end{equation*}
	By using the Kumar--Sloan technique \cite{Kumar1987}
	and a Galerkin approximation based on piecewise
	polynomials of degree at most $r-1$, they established
	superconvergence of order $O(h^{2r})$ in the infinity
	norm for both the approximate solution and its first
	derivative. In their numerical experiments, the authors
	used piecewise constant basis functions, corresponding
	to $r=1$. The resulting nonlinear algebraic systems
	were solved by the Newton--Kantorovich method.
	
	Another approach to the construction of high-order
	numerical methods for nonlinear boundary value problems
	is based on the reduction of the original differential
	problem to a fixed-point equation followed by the
	discretization of the corresponding integral operators.
	
	This approach was developed for nonlinear ordinary
	differential equations in
	\cite{Dang2021,Dang2024,Dang2025Fourth,Dang2025Second}, for nonlinear functional differential equations
	\cite{Dang2026a}                          
	and for integro-differential equations in
	\cite{Dang2022,Dang2026}.
	
	In particular, in \cite{Dang2026}, Dang et al.
	considered the problem
	\begin{equation}\label{eq:previous}
		\left\{
		\begin{aligned}
			u''(x)&=f\left(
			x,u(x),u'(x),
			\int_0^1K(x,t)\beta(u(t))\,dt
			\right), \quad 0<x<1,
			\\
			u(0)&=a_0,\qquad u(1)=a_1.
		\end{aligned}
		\right.
	\end{equation}
	By using a corrected trapezoidal quadrature formula,
	they constructed an eighth-order numerical method for
	the approximation of the solution and its first
	derivative.
	
	The purpose of the present paper is to develop this
	approach for problem \eqref{eq:problem}. Compared with
	problem \eqref{eq:previous}, the presence of the
	Volterra integral requires high-order approximation
	of integrals over intervals with a variable upper limit.
	In particular, the quadrature corrections at the
	moving endpoint must be evaluated at all grid points,
	including those close to the left endpoint.
	
	In the present paper we address these questions by
	constructing the discrete integral operators. The main results of the paper can be summarized as follows.
	
	\begin{enumerate}[(i)]
		
		\item
		We establish sufficient conditions for the existence
		and uniqueness of a solution of problem
		\eqref{eq:problem} and for the convergence of a
		continuous iterative method.
		
%
		\item
		Based on the continuous iterative method we construct a corresponding discrete iterative method with the use of Euler--Maclaurin quadrature formula and obtain error estimates for the approximate solution and its derivative.
		
		\item We perform numerical experiments on examples including all the examples in \cite{Agrawal2026} and \cite{Atshan2018} to show the eighth order convergence of the proposed method.
		
	\end{enumerate}
	
	The paper is organized as follows. In Section~2 we
	reduce the original problem to a fixed-point equation,
	establish sufficient conditions for the existence and
	uniqueness of a solution and propose an iterative
	method at the continuous level. Section~3 is devoted
	to the construction of the eighth-order discrete
	iterative method. In Section~4 we study the stability
	and convergence of the discrete method and derive
	error estimates. Numerical examples and comparisons
	with existing methods are presented in Section~5.
	Finally, some conclusions are given in Section~6.
\section{Existence and uniqueness of solutions and
	iterative method at the continuous level}
\label{sec:continuous}

\subsection{Reduction to a fixed-point problem}

For the investigation of problem \eqref{eq:problem},
we set
\begin{equation*}\label{eq:z}
	z(x)=\int_0^1K_1(x,t)g(u(t))\,dt,
\end{equation*}
\begin{equation*}\label{eq:w}
	w(x)=\int_0^xK_2(x,t)h(u(t))\,dt,
\end{equation*}
and
\begin{equation}\label{eq:phi}
	\varphi(x)=f(x,u(x),u'(x),z(x),w(x)).
\end{equation}

Then problem \eqref{eq:problem} becomes
\begin{equation}\label{eq:auxiliary}
	\left\{
	\begin{aligned}
		u''(x)&=\varphi(x),\qquad 0<x<1,
		\\
		u(0)&=a_0,\qquad u(1)=a_1.
	\end{aligned}
	\right.
\end{equation}

Since the homogeneous equation $u''(x)=0$ subject
to the homogeneous Dirichlet boundary conditions
has only the trivial solution, problem
\eqref{eq:auxiliary} has a unique solution for each
given $\varphi\in C[0,1]$.

The Green function of the corresponding homogeneous
boundary value problem has the form
\begin{equation*}\label{eq:G0}
	G_0(x,t)=
	\begin{cases}
		t(x-1),&0\leq t\leq x\leq1,\\
		x(t-1),&0\leq x\leq t\leq1.
	\end{cases}
\end{equation*}

Denote by
\begin{equation*}\label{eq:P1}
	P_1(x)=(a_1-a_0)x+a_0
\end{equation*}
the polynomial of degree at most one satisfying the
given boundary conditions.

Then the solution of problem \eqref{eq:auxiliary}
is represented in the form
\begin{equation}\label{eq:u-representation}
	u(x)=P_1(x)+\int_0^1G_0(x,t)\varphi(t)\,dt.
\end{equation}

Differentiating \eqref{eq:u-representation}, we obtain
\begin{equation*}\label{eq:y-representation}
	u'(x)=P_1'(x)+\int_0^1G_1(x,t)\varphi(t)\,dt,
\end{equation*}
where
\begin{equation*}\label{eq:G1}
	G_1(x,t)=\frac{\partial G_0(x,t)}{\partial x}
	=
	\begin{cases}
		t,&0\leq t<x\leq1,\\
		t-1,&0\leq x<t\leq1.
	\end{cases}
\end{equation*}

For each $\varphi\in C[0,1]$, put
\begin{align}
	u_\varphi(x)
	&=P_1(x)+\int_0^1G_0(x,t)\varphi(t)\,dt,
	\label{eq:uphi}\\
	y_\varphi(x)
	&=P_1'(x)+\int_0^1G_1(x,t)\varphi(t)\,dt,
	\label{eq:yphi}\\
	z_\varphi(x)
	&=\int_0^1K_1(x,t)g(u_\varphi(t))\,dt,
	\label{eq:zphi}\\
	w_\varphi(x)
	&=\int_0^xK_2(x,t)h(u_\varphi(t))\,dt.
	\label{eq:wphi}
\end{align}

Now, we define the nonlinear operator
$A:C[0,1]\to C[0,1]$ by the formula
\begin{equation}\label{eq:A}
	(A\varphi)(x)
	=f(x,u_\varphi(x),y_\varphi(x),
	z_\varphi(x),w_\varphi(x)).
\end{equation}

It follows from \eqref{eq:phi} and
\eqref{eq:uphi}--\eqref{eq:A} that problem
\eqref{eq:problem} is equivalent to the fixed-point
problem
\begin{equation*}\label{eq:fixed-point}
	\varphi=A\varphi.
\end{equation*}

More precisely, if $\varphi$ is a fixed point of $A$,
then the function $u$ determined by
\eqref{eq:u-representation} is a solution of problem
\eqref{eq:problem}. Conversely, if $u$ is a solution
of problem \eqref{eq:problem}, then $\varphi=u''$
is a fixed point of $A$.

\subsection{Existence and uniqueness of solutions}

In the space $C[0,1]$ we use the maximum norm
\(
\ninf{v}=\max_{0\leq x\leq1}|v(x)|.
\)
Set
\begin{equation*}\label{eq:M}
	\begin{aligned}
		M_0&=\max_{0\leq x\leq1}
		\int_0^1|G_0(x,t)|\,dt = \dfrac{1}{8}, \quad
		M_1=\max_{0\leq x\leq1}
		\int_0^1|G_1(x,t)|\,dt=\dfrac{1}{2}, \\
		M_F&=\max_{0\leq x\leq1}
		\int_0^1|K_1(x,t)|\,dt,\quad 
		M_V=\max_{0\leq x\leq1}
		\int_0^x|K_2(x,t)|\,dt.
	\end{aligned}
\end{equation*}

For a given number $M>0$, denote
\begin{equation*}\label{eq:R}
	\begin{aligned}
		R_0&=M_0M+\ninf{P_1},\quad
		R_1=M_1M+\ninf{P_1'},\\
		R_F&=M_F\max_{|s|\leq R_0}|g(s)|,\quad
		R_V=M_V\max_{|s|\leq R_0}|h(s)|.
	\end{aligned}
\end{equation*}

Introduce the domain
\begin{equation*}\label{eq:DM}
	\begin{aligned}
		D_M=\{(x,u,y,z,w):\;0\leq x\leq1,\,
		|u|\leq R_0,\, |y|\leq R_1,\,
		|z|\leq R_F,\, |w|\leq R_V\}
	\end{aligned}
\end{equation*}
and the closed ball
\begin{equation*}\label{eq:BM}
	B[0,M]=
	\{\varphi\in C[0,1]:\ninf{\varphi}\leq M\}.
\end{equation*}

From the representations
\eqref{eq:uphi}--\eqref{eq:wphi}, for any
$\varphi\in B[0,M]$, we have
\begin{equation*}\label{eq:bounds}
	\begin{aligned}
		\ninf{u_\varphi}&\leq R_0,
		&
		\ninf{y_\varphi}&\leq R_1,\\
		\ninf{z_\varphi}&\leq R_F,
		&
		\ninf{w_\varphi}&\leq R_V.
	\end{aligned}
\end{equation*}

For the investigation of the operator $A$ we make
the following assumptions.

\medskip
\noindent
{\bf (H1)}
The functions $K_1$ and $K_2$ are continuous on
$[0,1]\times[0,1]$ and $\Delta$, respectively.
There exists a number $M>0$ such that
$g,h\in C[-R_0,R_0]$, $f\in C(D_M)$, and
\begin{equation*}\label{eq:H1}
	|f(x,u,y,z,w)|\leq M,
	\qquad (x,u,y,z,w)\in D_M.
\end{equation*}

\medskip
\noindent
{\bf (H2)}
There exist nonnegative numbers
$L_0,L_1,L_2,L_3,\lambda_g,\lambda_h$
such that
\begin{equation*}\label{eq:H2}
	\begin{aligned}
		&|f(x,u_2,y_2,z_2,w_2)
		-f(x,u_1,y_1,z_1,w_1)|\\
		&\quad\leq L_0|u_2-u_1|
		+L_1|y_2-y_1|\\
		&\qquad+L_2|z_2-z_1|
		+L_3|w_2-w_1|
	\end{aligned}
\end{equation*}
for all $(x,u_i,y_i,z_i,w_i)\in D_M$, $i=1,2$,
and
\begin{equation*}\label{eq:H2gh}
	\begin{aligned}
		|g(u_2)-g(u_1)|
		&\leq\lambda_g|u_2-u_1|,\\
		|h(u_2)-h(u_1)|
		&\leq\lambda_h|u_2-u_1|
	\end{aligned}
\end{equation*}
for $|u_i|\leq R_0$, $i=1,2$.

\medskip
\noindent
{\bf (H3)}
The number
\begin{equation*}\label{eq:q}
	q=M_0L_0+M_1L_1+
	M_0M_FL_2\lambda_g+
	M_0M_VL_3\lambda_h
\end{equation*}
satisfies the condition
\(
q<1.
\)

\medskip

\begin{theorem}\label{thm:existence}
	Under assumptions {\rm (H1)--(H3)}, problem
	\eqref{eq:problem} has a unique solution
	$u\in C^2[0,1]$ satisfying the estimates
	\begin{equation*}\label{eq:solution-bounds}
		\begin{aligned}
			\ninf{u}&\leq M_0M+\ninf{P_1},\\
			\ninf{u'}&\leq M_1M+\ninf{P_1'}.
		\end{aligned}
	\end{equation*}
\end{theorem}

\begin{proof}
	By (H1), $A$ maps $B[0,M]$ into itself, while (H2) and (H3)
	ensure that $A$ is a contraction on $B[0,M]$.
	The conclusion follows from the Banach fixed-point theorem.
\end{proof}
\subsection{Continuous iterative method}

Starting from the successive approximation method
for finding a fixed point of the operator $A$, we
construct the following iterative method at the
continuous level.

\medskip

\noindent
{\bf Step 1.}
Choose an initial approximation
$\varphi_0\in B[0,M]$, for example,
\begin{equation}\label{eq:phi0}
	\varphi_0(x)=f(x,0,0,0,0),
	\qquad 0\leq x\leq1.
\end{equation}

\medskip

\noindent
{\bf Step 2.}
Knowing $\varphi_m(x)$, $m=0,1,2,\ldots$,
compute
\begin{align}
	u_m(x)&=P_1(x)+
	\int_0^1G_0(x,t)\varphi_m(t)\,dt,
	\label{eq:um}\\
	y_m(x)&=P_1'(x)+
	\int_0^1G_1(x,t)\varphi_m(t)\,dt,
	\label{eq:ym}\\
	z_m(x)&=\int_0^1K_1(x,t)g(u_m(t))\,dt,
	\label{eq:zm}\\
	w_m(x)&=\int_0^xK_2(x,t)h(u_m(t))\,dt.
	\label{eq:wm}
\end{align}

\medskip

\noindent
{\bf Step 3.}
Update
\begin{equation}\label{eq:phim}
	\varphi_{m+1}(x)=
	f(x,u_m(x),y_m(x),z_m(x),w_m(x)).
\end{equation}

\begin{theorem}\label{thm:continuous}
	Under assumptions {\rm (H1)--(H3)}, the iterative
	method \eqref{eq:phi0}--\eqref{eq:phim} converges
	to the fixed point $\varphi^*$ of $A$ in $B[0,M]$.
	Moreover, we have the estimates
	\begin{equation*}\label{eq:continuous-error}
		\begin{aligned}
			\ninf{u_m-u}\leq M_0p_m,\quad
			\ninf{y_m-u'}\leq M_1p_m,
		\end{aligned}
	\end{equation*}
	where
	\begin{equation}\label{eq:pm}
		p_m=\frac{q^m}{1-q}
		\ninf{\varphi_1-\varphi_0}
	\end{equation}
	and $u$ is the solution corresponding to $\varphi^*$.
\end{theorem}

\begin{proof}
	Since $\varphi_{m+1}=A\varphi_m$ and $A$ is a contraction
	on $B[0,M]$ with constant $q<1$, the convergence and error
	estimates follow directly from the Banach fixed-point theorem
	and the above estimates.
\end{proof}
\section{Construction of the eighth-order numerical method}
\label{sec:construction}

In order to construct a high-order numerical method
for solving problem \eqref{eq:problem}, we discretize
the continuous iterative method
\eqref{eq:phi0}--\eqref{eq:phim} by applying
corrected Euler--Maclaurin quadrature formulas to
the integrals in \eqref{eq:um}--\eqref{eq:wm}.

Throughout this section and the next one, we assume
that the functions $f$, $g$, $h$, $K_1$ and $K_2$
are sufficiently smooth. More precisely, we assume
that $K_1\in C^8([0,1]^2)$, $K_2\in C^8(\Delta)$
and that $f$, $g$ and $h$ are of class $C^8$ in
neighborhoods of their respective domains
considered in Section~2.
With the initial approximation
$\varphi_0$ chosen as in \eqref{eq:phi0},
it is easy to verify by induction that
\[
\varphi_m,z_m,w_m\in C^8[0,1],\qquad
u_m\in C^{10}[0,1],\qquad
y_m\in C^9[0,1],
\quad m=0,1,\ldots.
\]

\subsection{Corrected Euler--Maclaurin quadrature formulas}

Let $[a,b]$ be divided into $N$ equal subintervals.
Put
\(
\wh=(b-a)/N
\)
and introduce the uniform grid
\[
\gridd=\{x_i=a+(i-1)\wh,\quad i=1,\ldots,N+1\}.
\]

For a function $\Phi(t)$, denote
$\Phi_i=\Phi(x_i)$ and
\begin{equation}\label{eq:trap}
	T_{\Phi}(\wh)
	=\frac{\wh}{2}(\Phi_1+\Phi_{N+1})
	+\wh\sum_{i=2}^{N}\Phi_i.
\end{equation}

For $\Phi\in C^8[a,b]$, the Euler--Maclaurin
quadrature formula (see \cite{SidiPennline}) gives
\begin{equation}\label{eq:EM}
	\begin{aligned}
		\int_a^b\Phi(t)\,dt
		={}&T_{\Phi}(\wh)
		-\frac{\wh^2}{12}
		[\Phi'(b)-\Phi'(a)]
		+\frac{\wh^4}{720}
		[\Phi'''(b)-\Phi'''(a)]\\
		&-\frac{\wh^6}{30240}
		[\Phi^{(5)}(b)-\Phi^{(5)}(a)]
		+O(\wh^8).
	\end{aligned}
\end{equation}

Now, suppose that $\Phi$ is continuous on $[a,b]$ and
may have discontinuous derivatives at a grid point
$x\in(a,b)$. Assume that the restrictions of $\Phi$
to $[a,x]$ and $[x,b]$ belong to $C^8[a,x]$ and
$C^8[x,b]$, respectively.

For a function $v$ having one-sided limits at $x$,
denote its jump by
\[
[v]_x=v(x^+)-v(x^-).
\]

Applying formula \eqref{eq:EM} separately on $[a,x]$ and $[x,b]$
and adding the resulting equalities, we obtain the
corrected trapezoidal quadrature formula (see \cite{SidiPennline})
\begin{equation}\label{eq:EMjump}
	\begin{aligned}
		\int_a^b\Phi(t)\,dt
		={}&T_\Phi(\bar h)
		-\frac{\bar h^2}{12}
		\big\{\Phi'(b)-\Phi'(a)-[\Phi']_x\big\}\\
		&+\frac{\bar h^4}{720}
		\big\{\Phi'''(b)-\Phi'''(a)-[\Phi''']_x\big\}\\
		&-\frac{\bar h^6}{30240}
		\big\{\Phi^{(5)}(b)-\Phi^{(5)}(a)
		-[\Phi^{(5)}]_x\big\}
		+O(\bar h^8).
	\end{aligned}
\end{equation}

If $\Phi$ itself has a jump at $x$, then in
\eqref{eq:EMjump}, $T_\Phi(\bar h)$
should be replaced by $T_{\Phi^*}(\bar h)$, where
\begin{equation*}\label{eq:average}
	\Phi^*(t)=
	\begin{cases}
		\Phi(t), & t\neq x,\\[2mm]
		\displaystyle\frac{\Phi(x^-)+\Phi(x^+)}{2},
		& t=x.
	\end{cases}
\end{equation*}

In the sequel we shall use formulas \eqref{eq:EM}
and \eqref{eq:EMjump} for the discretization of the
integral operators in the continuous iterative method.

For this purpose, we consider the uniform grid
\begin{equation}\label{eq:grid}
	\gridd=\{x_i=(i-1)\wh,\quad i=1,\ldots,N+1\},
\qquad \wh=1/N.
\end{equation}

By $D_p^{(r)}v_i$ we denote a finite-difference
approximation of the $r$th derivative of $v$ at
$x_i$ with accuracy of order $p$, i.e.,
\begin{equation*}\label{eq:Dpr}
	v^{(r)}(x_i)=D_p^{(r)}v_i+O(\wh^p),
\end{equation*}
provided that $v\in C^{r+p}[0,1]$. 
For the construction of these approximations,
we use the general difference formulas for
numerical differentiation \cite{Li}.

For the fixed finite-difference stencils used
below, we also have
\begin{equation}\label{eq:Dpr-bound}
	|D_p^{(r)}V_i|
	\leq C_{p,r}\wh^{-r}
	\max_{1\leq j\leq N+1}|V_j|
\end{equation}
for any grid function $V$, where $C_{p,r}$ is
a positive constant independent of $\wh$, $i$
and $V$.

\subsection{Discretization of the Green-function integrals}

For the discretization of the integrals in
\eqref{eq:um} and \eqref{eq:ym}, we use the
eighth-order quadrature formulas established in
\cite{Dang2026}. For convenience,
we recall these formulas below.

Let $\varphi\in C^8[0,1]$ and denote
\[
\varphi_j=\varphi(x_j),\qquad j=1,\ldots,N+1.
\]

For a fixed grid point $x_i$, put
\[
\Phi_0(t)=G_0(x_i,t)\varphi(t),\qquad
\Phi_1(t)=G_1(x_i,t)\varphi(t).
\]

Then, for $i=1,\ldots,N+1$, we have
\begin{equation}\label{eq:Gconsistency}
	\begin{aligned}
		\int_0^1G_0(x_i,t)\varphi(t)\,dt
		&=L_8(G_0,x_i)\varphi+O(\wh^8),\\
		\int_0^1G_1(x_i,t)\varphi(t)\,dt
		&=L_8(G_1,x_i)\varphi+O(\wh^8),
	\end{aligned}
\end{equation}
where
\begin{equation}\label{eq:L8G0}
	\begin{aligned}
		L_8(G_0,x_i)\varphi
		={}&T_{\Phi_0}(\wh)
		-\frac{\wh^2}{12}
		\left[
		x_i\varphi_{N+1}
		-(x_i-1)\varphi_1-\varphi_i
		\right]\\
		&+\frac{\wh^4}{240}
		\left[
		x_iD_4^{(2)}\varphi_{N+1}
		\right.
		\left.
		-(x_i-1)D_4^{(2)}\varphi_1
		-D_4^{(2)}\varphi_i
		\right]\\
		&-\frac{\wh^6}{6048}
		\left[
		x_iD_2^{(4)}\varphi_{N+1}
		\right.
	\left.
		-(x_i-1)D_2^{(4)}\varphi_1
		-D_2^{(4)}\varphi_i
		\right]
	\end{aligned}
\end{equation}
and
\begin{equation}\label{eq:L8G1}
	\begin{aligned}
		L_8(G_1,x_i)\varphi
		={}&T_{\Phi_1^*}(\wh)
		-\frac{\wh^2}{12}
		\left[
		\varphi_{N+1}-\varphi_1
		+D_6^{(1)}\varphi_i
		\right]\\
		&+\frac{\wh^4}{720}
		\left[
		3D_4^{(2)}\varphi_{N+1}
		-3D_4^{(2)}\varphi_1
		+D_4^{(3)}\varphi_i
		\right]\\
		&-\frac{\wh^6}{30240}
		\left[
		5D_2^{(4)}\varphi_{N+1}
		-5D_2^{(4)}\varphi_1
		+D_2^{(5)}\varphi_i
		\right].
	\end{aligned}
\end{equation}
Here, the function $\Phi_1^*$ is defined by
\begin{equation*}\label{eq:Phi1star}
	\Phi_1^*(t)=
	\begin{cases}
		G_1(x_i,t)\varphi(t),&t\neq x_i,\\[1mm]
		\left(x_i-\dfrac12\right)\varphi_i,
		&t=x_i,\quad 2\leq i\leq N,\\[2mm]
		-\varphi_1,&t=x_i=0,\\[1mm]
		\varphi_{N+1},&t=x_i=1.
	\end{cases}
\end{equation*}
At the interior grid points, the value of
$\Phi_1^*$ at the point of discontinuity is the
arithmetic mean of its one-sided limits, whereas
at the endpoints the corresponding one-sided
limits are used.
The remainder terms in
\eqref{eq:Gconsistency} are uniform with respect
to $i$.

\subsection{Discretization of the Fredholm integral}

For the discretization of the Fredholm integral in
\eqref{eq:zm}, we use the eighth-order quadrature
formula established in \cite[formulas~(3.6) and (3.9)]
{Dang2026}. For convenience, we recall this formula
in the notation of the present paper.

Let $\varphi\in C^8[0,1]$ and let $u$ and $y$ be
the functions defined by \eqref{eq:uphi} and
\eqref{eq:yphi}, respectively, for the given
function $\varphi$. Clearly,
\begin{equation}\label{eq:u-derivatives}
	\begin{aligned}
		u'=y,\quad u''=\varphi,\quad
		u'''=\varphi',\quad
		u^{(4)}=\varphi'',\quad
		u^{(5)}=\varphi'''.
	\end{aligned}
\end{equation}

For a fixed grid point $x_i$, put
\begin{equation*}\label{eq:PhiF}
	\Phi_{K_1,g}(t)=K_1(x_i,t)g(u(t)).
\end{equation*}

The correction terms in the eighth-order quadrature
formula involve the first, third and fifth derivatives
of $\Phi_{K_1,g}(t)$ at the endpoints of the interval
$[0,1]$. To evaluate these derivatives, we first
introduce some quantities associated with the
derivatives of the composite function $g(u(t))$.

For brevity, denote
\[
u_j=u(x_j),\qquad
y_j=y(x_j),\qquad
\varphi_j=\varphi(x_j),
\]
and
\[
K_{1,ij}=K_1(x_i,x_j),\qquad
K_{1,ij}^{[r]}=
\frac{\partial^r K_1}{\partial t^r}(x_i,x_j),
\qquad r=1,\ldots,5.
\]

Taking into account \eqref{eq:u-derivatives}, for
$j\in\{1,N+1\}$, put
\begin{equation}\label{eq:d1}
	D_1(x_j)=g'(u_j)y_j,
\end{equation}
\begin{equation}\label{eq:d2}
	D_2(x_j)=g''(u_j)y_j^2+g'(u_j)\varphi_j,
\end{equation}
\begin{equation}\label{eq:d3hat}
	\begin{aligned}
		\widehat D_3(x_j)
		={}g'''(u_j)y_j^3
		+3g''(u_j)y_j\varphi_j
		+g'(u_j)D_4^{(1)}\varphi_j,
	\end{aligned}
\end{equation}
\begin{equation}\label{eq:d3bar}
	\begin{aligned}
		\overline D_3(x_j)
		={}g'''(u_j)y_j^3
		+3g''(u_j)y_j\varphi_j
		+g'(u_j)D_2^{(1)}\varphi_j,
	\end{aligned}
\end{equation}
\begin{equation}\label{eq:d4bar}
	\begin{aligned}
		\overline D_4(x_j)
		={}&g^{(4)}(u_j)y_j^4
		+6g'''(u_j)y_j^2\varphi_j
		+3g''(u_j)\varphi_j^2\\
		&+4g''(u_j)y_jD_2^{(1)}\varphi_j
		+g'(u_j)D_2^{(2)}\varphi_j,
	\end{aligned}
\end{equation}
and
\begin{equation}\label{eq:d5bar}
	\begin{aligned}
		\overline D_5(x_j)
		={}&g^{(5)}(u_j)y_j^5
		+10g^{(4)}(u_j)y_j^3\varphi_j\\
		&+15g'''(u_j)y_j\varphi_j^2
		+10g'''(u_j)y_j^2D_2^{(1)}\varphi_j\\
		&+10g''(u_j)\varphi_jD_2^{(1)}\varphi_j
		+5g''(u_j)y_jD_2^{(2)}\varphi_j
		+g'(u_j)D_2^{(3)}\varphi_j.
	\end{aligned}
\end{equation}

Here $D_1(x_j)$ and $D_2(x_j)$ are the exact first
and second derivatives of $g(u(t))$ at $t=x_j$,
respectively. The quantities $\widehat D_3(x_j)$
and $\overline D_3(x_j)$ approximate its third
derivative with fourth- and second-order accuracy,
respectively, whereas $\overline D_4(x_j)$ and
$\overline D_5(x_j)$ approximate its fourth and
fifth derivatives with second-order accuracy.

Using Leibniz's rule, we introduce the following
quantities for the evaluation of the correction
terms:
\begin{equation}\label{eq:EF1}
	\mathcal E_{1,ij}^{F}
	=K_{1,ij}^{[1]}g(u_j)
	+K_{1,ij}D_1(x_j),
\end{equation}
\begin{equation}\label{eq:EF3}
	\begin{aligned}
		\mathcal E_{3,ij}^{F}
		={}K_{1,ij}^{[3]}g(u_j)
		+3K_{1,ij}^{[2]}D_1(x_j)
		+3K_{1,ij}^{[1]}D_2(x_j)
		+K_{1,ij}\widehat D_3(x_j),
	\end{aligned}
\end{equation}
and
\begin{equation}\label{eq:EF5}
	\begin{aligned}
		\mathcal E_{5,ij}^{F}
		&={}K_{1,ij}^{[5]}g(u_j)
		+5K_{1,ij}^{[4]}D_1(x_j)\\
		&+10K_{1,ij}^{[3]}D_2(x_j)
		+10K_{1,ij}^{[2]}\overline D_3(x_j)
		+5K_{1,ij}^{[1]}\overline D_4(x_j)
		+K_{1,ij}\overline D_5(x_j).
	\end{aligned}
\end{equation}

It follows from the above formulas that
\begin{equation}\label{eq:EFaccuracy}
	\begin{aligned}
		\Phi_{K_1,g}'(x_j)
		=\mathcal E_{1,ij}^{F},\,
		\Phi_{K_1,g}'''(x_j)
		=\mathcal E_{3,ij}^{F}+O(\wh^4),\,
		\Phi_{K_1,g}^{(5)}(x_j)
		=\mathcal E_{5,ij}^{F}+O(\wh^2).
	\end{aligned}
\end{equation}

Now, we define the discrete Fredholm integral
operator by
\begin{equation}\label{eq:LF}
	\begin{aligned}
		L_8(K_1,x_i)g(u)
		={}&T_{\Phi_{K_1,g}}(\wh)
		-\frac{\wh^2}{12}
		\left[
		\mathcal E_{1,i,N+1}^{F}
		-\mathcal E_{1,i1}^{F}
		\right]\\
		&+\frac{\wh^4}{720}
		\left[
		\mathcal E_{3,i,N+1}^{F}
		-\mathcal E_{3,i1}^{F}
		\right]
		-\frac{\wh^6}{30240}
		\left[
		\mathcal E_{5,i,N+1}^{F}
		-\mathcal E_{5,i1}^{F}
		\right],
	\end{aligned}
\end{equation}
where $T_{\Phi_{K_1,g}}(\wh)$ is the trapezoidal
quadrature formula defined by \eqref{eq:trap}.

Then, taking into account \eqref{eq:EFaccuracy}
and the corrected trapezoidal quadrature formula,
we obtain
\begin{equation}\label{eq:Fconsistency}
	\int_0^1 K_1(x_i,t)g(u(t))\,dt
	=L_8(K_1,x_i)g(u)+O(\wh^8),
\end{equation}
where the remainder term is uniform with respect
to $i=1,\ldots,N+1$.

\subsection{Discretization of the Volterra integral}

For the discretization of the Volterra integral, we
proceed in a manner similar to that used for the
Fredholm integral in the preceding subsection.

Let $\varphi\in C^8[0,1]$ and let $u$ and $y$ be
the functions defined by \eqref{eq:uphi} and
\eqref{eq:yphi}, respectively. 

For a fixed grid point $x_i$, $i=2,\ldots,N+1$, put
\begin{equation*}\label{eq:PhiV}
	\Phi_{K_2,h}(t)=K_2(x_i,t)h(u(t)),
	\qquad 0\leq t\leq x_i.
\end{equation*}

The composite trapezoidal quadrature formula for
this function on the interval $[0,x_i]$ is given by
\begin{equation}\label{eq:trapV}
	\begin{aligned}
		T_{\Phi_{K_2,h}}(\wh;x_i)
		=\wh\bigg[
		\frac{1}{2}\Phi_{K_2,h}(x_1)
		+\sum_{j=2}^{i-1}\Phi_{K_2,h}(x_j)
		+\frac{1}{2}\Phi_{K_2,h}(x_i)
		\bigg],
	\end{aligned}
\end{equation}
where the sum is understood to be zero if $i=2$.

For brevity, denote
\[
K_{2,ij}=K_2(x_i,x_j),\qquad
K_{2,ij}^{[r]}=
\frac{\partial^r K_2}{\partial t^r}(x_i,x_j),
\qquad r=1,\ldots,5.
\]

For $j\in\{1,i\}$, define the quantities
\[
H_1(x_j),\quad H_2(x_j),\quad
\widehat H_3(x_j),\quad
\overline H_3(x_j),\quad
\overline H_4(x_j),\quad
\overline H_5(x_j)
\]
by \eqref{eq:d1}--\eqref{eq:d5bar}, respectively,
with $g$ replaced by $h$.

Here, the finite difference operators
$D_4^{(1)}$, $D_2^{(1)}$, $D_2^{(2)}$ and
$D_2^{(3)}$ are applied on the whole grid on
$[0,1]$, with the appropriate difference formulas
chosen according to the position of the grid point
$x_j$.

Analogously to \eqref{eq:EF1}--\eqref{eq:EF5},
we introduce the following quantities for the
evaluation of the correction terms:
\begin{equation}\label{eq:EV1}
	\mathcal E_{1,ij}^{V}
	=K_{2,ij}^{[1]}h(u_j)
	+K_{2,ij}H_1(x_j),
\end{equation}
\begin{equation}\label{eq:EV3}
	\begin{aligned}
		\mathcal E_{3,ij}^{V}
		={}K_{2,ij}^{[3]}h(u_j)
		+3K_{2,ij}^{[2]}H_1(x_j)
		+3K_{2,ij}^{[1]}H_2(x_j)
		+K_{2,ij}\widehat H_3(x_j),
	\end{aligned}
\end{equation}
and
\begin{equation}\label{eq:EV5}
	\begin{aligned}
		\mathcal E_{5,ij}^{V}
		&={}K_{2,ij}^{[5]}h(u_j)
		+5K_{2,ij}^{[4]}H_1(x_j)\\
		&+10K_{2,ij}^{[3]}H_2(x_j)
		+10K_{2,ij}^{[2]}\overline H_3(x_j)
		+5K_{2,ij}^{[1]}\overline H_4(x_j)
		+K_{2,ij}\overline H_5(x_j).
	\end{aligned}
\end{equation}

It follows that, for $j\in\{1,i\}$,
\begin{equation}\label{eq:EVaccuracy}
	\begin{aligned}
		\Phi_{K_2,h}'(x_j)
		=\mathcal E_{1,ij}^{V},\,
		\Phi_{K_2,h}'''(x_j)
		=\mathcal E_{3,ij}^{V}+O(\wh^4),\,
		\Phi_{K_2,h}^{(5)}(x_j)
		=\mathcal E_{5,ij}^{V}+O(\wh^2),
	\end{aligned}
\end{equation}
where the remainder terms are uniform with respect
to $i$.

We now define the discrete Volterra integral
operator by
\begin{equation}\label{eq:LV}
	\begin{aligned}
		L_8(K_2,x_i)h(u)
		={}&T_{\Phi_{K_2,h}}(\wh;x_i)
		-\frac{\wh^2}{12}
		\left[
		\mathcal E_{1,ii}^{V}
		-\mathcal E_{1,i1}^{V}
		\right]\\
		&+\frac{\wh^4}{720}
		\left[
		\mathcal E_{3,ii}^{V}
		-\mathcal E_{3,i1}^{V}
		\right]
		-\frac{\wh^6}{30240}
		\left[
		\mathcal E_{5,ii}^{V}
		-\mathcal E_{5,i1}^{V}
		\right],
	\end{aligned}
\end{equation}
for $i=2,\ldots,N+1$, and set
\begin{equation}\label{eq:LV0}
	L_8(K_2,x_1)h(u)=0.
\end{equation}

Applying the corrected trapezoidal quadrature
formula on the interval $[0,x_i]$ and taking
into account \eqref{eq:EVaccuracy}, we obtain
\begin{equation}\label{eq:Vconsistency}
	\int_0^{x_i} K_2(x_i,t)h(u(t))\,dt
	=L_8(K_2,x_i)h(u)+O(\wh^8),
\end{equation}
where the remainder term is uniform with respect
to $i=1,\ldots,N+1$.

\subsection{The discrete iterative method}

Using the eighth-order quadrature formulas established
in the preceding subsections, we construct a discrete
counterpart of the continuous iterative method
described in Section~2.

For a grid function $V$ defined on ${\omega}_{\wh}$, we use the grid norm 
\begin{equation*}\label{eq:gridnorm}
	\|V\|_{\wh}
	=\max_{1\leq i\leq N+1}|V(x_i)|.
\end{equation*}

Let $\Phi_m$, $U_m$, $Y_m$, $Z_m$ and $W_m$
be the grid functions approximating
$\varphi_m$, $u_m$, $y_m$, $z_m$ and $w_m$,
respectively.

The discrete iterative method is constructed
as follows.

\medskip
\noindent
\textbf{Step 1.}
Set
\begin{equation}\label{eq:discretePhi0}
	\Phi_0(x_i)=f(x_i,0,0,0,0),
	\qquad i=1,\ldots,N+1.
\end{equation}

\medskip
\noindent
\textbf{Step 2.}
For $m=0,1,\ldots$, given $\Phi_m$, compute
successively
\begin{equation}\label{eq:discreteU}
	U_m(x_i)=P_1(x_i)+L_8(G_0,x_i)\Phi_m,
\end{equation}
\begin{equation}\label{eq:discreteY}
	Y_m(x_i)=P_1'(x_i)+L_8(G_1,x_i)\Phi_m.
\end{equation}
\begin{equation}\label{eq:discreteZ}
	Z_m(x_i)=L_8(K_1,x_i)g(U_m),
\end{equation}
\begin{equation}\label{eq:discreteW}
	W_m(x_i)=L_8(K_2,x_i)h(U_m),
\end{equation}
for $i=1,\ldots,N+1$.

In evaluating the correction terms in
\eqref{eq:discreteZ} and \eqref{eq:discreteW},
the functions $u$, $y$ and $\varphi$ are replaced
by the grid functions $U_m$, $Y_m$ and $\Phi_m$,
respectively. In particular, the finite difference
operators appearing in these correction terms
are applied to $\Phi_m$.

\medskip
\noindent
\textbf{Step 3.}
Compute
\begin{equation}\label{eq:discretePhi}
	\begin{aligned}
		\Phi_{m+1}(x_i)
		=f\big(x_i,U_m(x_i),Y_m(x_i),
		Z_m(x_i),W_m(x_i)\big),
	\end{aligned}
\end{equation}
for $i=1,\ldots,N+1$.

\medskip
\noindent
\textbf{Step 4.}
If
\begin{equation}\label{eq:stopping}
	\|\Phi_{m+1}-\Phi_m\|_{\wh}
	\leq\varepsilon,
\end{equation}
where $\varepsilon>0$ is a prescribed tolerance,
terminate the iterative process. Otherwise, set
$m:=m+1$ and return to Step~2.

Upon termination, the grid functions $U_m$ and
$Y_m$ are taken as approximations to the solution
$u$ and its first derivative $u'$, respectively.

\section{Error estimates of the discrete iterative method}
\label{sec:error}

In this section, we establish error estimates for the
discrete iterative method constructed in Section~3.

We first establish some estimates for the discrete
integral operators introduced in Section~3.

\begin{lemma}\label{lem:boundedness}
	{\rm (i)}
	There exist positive constants $B_1$ and $B_2$
	independent of $\wh$ such that, for any grid
	function $V$, we have
	\begin{equation}\label{eq:boundednessG}
		\begin{aligned}
			\max_{x_i\in\gridd}|L_8(G_0,x_i)V|
			&\leq B_1\nh{V},\\
			\max_{x_i\in\gridd}|L_8(G_1,x_i)V|
			&\leq B_2\nh{V}.
		\end{aligned}
	\end{equation}
	
	{\rm (ii)}
	Let $\varphi\in C^8[0,1]$ and let $u$ and $y$
	be the functions defined by \eqref{eq:uphi}
	and \eqref{eq:yphi}, respectively. Suppose
	that $u$ and
	the grid functions $\Phi$, $U$ and $Y$
	satisfy the estimates
	\begin{equation}\label{eq:lemma-assumption}
		\begin{aligned}
			\nh{\Phi-\varphi}=O(\wh^8),\quad
			\nh{U-u}=O(\wh^8),\quad
			\nh{Y-y}=O(\wh^8).
		\end{aligned}
	\end{equation}
	Then, we have
	\begin{equation}\label{eq:boundednessFV}
		\begin{aligned}
			\max_{x_i\in\gridd}
			|L_8(K_1,x_i)g(U)
			-L_8(K_1,x_i)g(u)|
			&=O(\wh^8),\\
			\max_{x_i\in\gridd}
			|L_8(K_2,x_i)h(U)
			-L_8(K_2,x_i)h(u)|
			&=O(\wh^8).
		\end{aligned}
	\end{equation}
\end{lemma}

\begin{proof}
	{\rm (i)}
	Since the functions $G_0$ and $G_1$ are bounded,
	the trapezoidal sums in \eqref{eq:L8G0} and
	\eqref{eq:L8G1} are bounded in absolute value
	by $C\nh{V}$.
	
	Moreover, by \eqref{eq:Dpr-bound}, we have
	\[
	\wh^k|D_p^{(r)}V_j|
	\leq C_{p,r}\wh^{k-r}\nh{V}.
	\]
	Notice that $k>r$ for all the finite difference
	terms occurring in \eqref{eq:L8G0} and
	\eqref{eq:L8G1}. Therefore, the estimates
	\eqref{eq:boundednessG} follow immediately
	from these formulas.
	
	{\rm (ii)}
	First, we prove the first estimate in
	\eqref{eq:boundednessFV}.
	
	By the smoothness of $g$ and
	\eqref{eq:lemma-assumption}, we have
	\[
	\nh{g(U)-g(u)}
	\leq C\nh{U-u}=O(\wh^8).
	\]
	Therefore, the difference between the
	corresponding trapezoidal sums in
	\eqref{eq:LF} is $O(\wh^8)$.
	
	Consider now the correction terms in
	\eqref{eq:LF}. From \eqref{eq:Dpr-bound}
	and \eqref{eq:lemma-assumption}, we obtain
	\begin{equation}\label{eq:difference-error}
		\begin{aligned}
			|D_p^{(r)}(\Phi-\varphi)_j|
			\leq C_{p,r}\wh^{-r}
			\nh{\Phi-\varphi}
			=O(\wh^{8-r}).
		\end{aligned}
	\end{equation}
	
	Since $\varphi\in C^8[0,1]$, the finite
	differences of $\varphi$ occurring in
	\eqref{eq:d3hat}--\eqref{eq:d5bar} are
	bounded independently of $\wh$. By
	\eqref{eq:difference-error}, the same is
	true for the corresponding finite differences
	of $\Phi$.
	
	Denote by $\delta\mathcal E_{r,ij}^{F}$,
	$r=1,3,5$, the difference between the values
	of $\mathcal E_{r,ij}^{F}$ computed for
	$(U,Y,\Phi)$ and $(u,y,\varphi)$, respectively.
	
	Using \eqref{eq:lemma-assumption} and
	\eqref{eq:difference-error}, from
	\eqref{eq:d1}--\eqref{eq:d5bar} and
	\eqref{eq:EF1}--\eqref{eq:EF5}, we obtain
	\begin{equation*}\label{eq:EF-error}
		\begin{aligned}
			\delta\mathcal E_{1,ij}^{F}
			=O(\wh^8),\quad
			\delta\mathcal E_{3,ij}^{F}
			=O(\wh^7),\quad
			\delta\mathcal E_{5,ij}^{F}
			=O(\wh^5),
		\end{aligned}
	\end{equation*}
	for $j=1,N+1$.
	
	Consequently, the differences between the
	corresponding correction terms in
	\eqref{eq:LF} are of orders $O(\wh^{10})$,
	$O(\wh^{11})$ and $O(\wh^{11})$, respectively.
	
	Thus, taking into account \eqref{eq:LF},
	we obtain
	\[
	\max_{x_i\in\gridd}
	|L_8(K_1,x_i)g(U)
	-L_8(K_1,x_i)g(u)|=O(\wh^8).
	\]
	
	The second estimate in \eqref{eq:boundednessFV}
	is proved in a similar way by using
	\eqref{eq:EV1}--\eqref{eq:EV5},
	\eqref{eq:LV} and \eqref{eq:LV0}.
	
	Notice that the estimate
	\eqref{eq:difference-error} holds uniformly
	at all grid points, including the moving
	endpoint $x_i$ of the Volterra integral.
	Moreover, the sum of the weights in the
	trapezoidal formula \eqref{eq:trapV} is
	$x_i\leq1$. Therefore, the resulting estimate
	is uniform with respect to $i$.
\end{proof}

\begin{remark}\label{rem:boundedness}
	The estimates \eqref{eq:boundednessG} express
	the boundedness of the discrete integral
	operators corresponding to the Green function
	and its first derivative. The estimates
	\eqref{eq:boundednessFV} show that the use
	of eighth-order approximations to $u$, $y$
	and $\varphi$ in the discrete Fredholm and
	Volterra integral operators preserves the
	order of accuracy of the quadrature formulas.
\end{remark}

In order to establish error estimates for the
proposed discrete iterative method, we need the
following result.

\begin{proposition}\label{prop:consistency}
	Under assumptions {\rm (H1)--(H3)} and the
	smoothness assumptions stated at the beginning
	of Section~3, for each fixed $m=0,1,2,\ldots$,
	we have
	\begin{equation}\label{eq:iteration-errors}
		\begin{aligned}
			\nh{\Phi_m-\varphi_m}&=O(\wh^8),\quad
			\nh{U_m-u_m}=O(\wh^8),\\
			\nh{Y_m-y_m}&=O(\wh^8),\quad
			\nh{Z_m-z_m}=O(\wh^8),\quad
			\nh{W_m-w_m}=O(\wh^8).
		\end{aligned}
	\end{equation}
\end{proposition}

\begin{proof}
	We prove the proposition by induction on $m$.
	
	Indeed, for $m=0$, from \eqref{eq:phi0} and
	\eqref{eq:discretePhi0}, we have
	\[
	\Phi_0(x_i)=\varphi_0(x_i)=f(x_i,0,0,0,0),
	\qquad i=1,\ldots,N+1.
	\]
	Therefore,
	\begin{equation}\label{eq:Phi0-error}
		\nh{\Phi_0-\varphi_0}=0.
	\end{equation}
	
	Next, from \eqref{eq:um} and
	\eqref{eq:Gconsistency}, we have
	\begin{equation}\label{eq:u0-approximation}
		u_0(x_i)=P_1(x_i)
		+L_8(G_0,x_i)\varphi_0+O(\wh^8).
	\end{equation}
	On the other hand, by \eqref{eq:discreteU},
	\[
	U_0(x_i)=P_1(x_i)+L_8(G_0,x_i)\Phi_0.
	\]
	From the last two equalities, taking into
	account \eqref{eq:Phi0-error}, we obtain
	\[
	\begin{aligned}
		U_0(x_i)-u_0(x_i)
		=L_8(G_0,x_i)(\Phi_0-\varphi_0)
		+O(\wh^8)
		=O(\wh^8).
	\end{aligned}
	\]
	Hence,
	\begin{equation}\label{eq:U0-error}
		\nh{U_0-u_0}=O(\wh^8).
	\end{equation}
	
	Similarly, from \eqref{eq:ym},
	\eqref{eq:discreteY} and the second formula
	in \eqref{eq:Gconsistency}, we get
	\[
	\begin{aligned}
		Y_0(x_i)-y_0(x_i)
		=L_8(G_1,x_i)(\Phi_0-\varphi_0)
		+O(\wh^8)
		=O(\wh^8).
	\end{aligned}
	\]
	Consequently,
	\begin{equation}\label{eq:Y0-error}
		\nh{Y_0-y_0}=O(\wh^8).
	\end{equation}
	
	Further, from \eqref{eq:zm} and
	\eqref{eq:discreteZ}, taking into account
	\eqref{eq:Fconsistency}, we obtain
	\[
	\begin{aligned}
		Z_0(x_i)-z_0(x_i)
		={}L_8(K_1,x_i)g(U_0)
		-L_8(K_1,x_i)g(u_0)+O(\wh^8).
	\end{aligned}
	\]
	By \eqref{eq:Phi0-error}--\eqref{eq:Y0-error}
	and the first estimate in
	\eqref{eq:boundednessFV} of
	Lemma~\ref{lem:boundedness}, we have
	\begin{equation*}\label{eq:Z0-error}
		\nh{Z_0-z_0}=O(\wh^8).
	\end{equation*}
	
	Analogously, from \eqref{eq:wm},
	\eqref{eq:discreteW} and
	\eqref{eq:Vconsistency}, we get
	\[
	\begin{aligned}
		W_0(x_i)-w_0(x_i)
		={}L_8(K_2,x_i)h(U_0)
		-L_8(K_2,x_i)h(u_0)+O(\wh^8).
	\end{aligned}
	\]
	Using the second estimate in
	\eqref{eq:boundednessFV} of
	Lemma~\ref{lem:boundedness}, we obtain
	\begin{equation*}\label{eq:W0-error}
		\nh{W_0-w_0}=O(\wh^8).
	\end{equation*}
	
	Thus, all the estimates in
	\eqref{eq:iteration-errors} are valid for
	$m=0$.
	
	Now, suppose that these estimates are valid
	for some $m\geq0$. We shall prove that they
	are also valid for $m+1$.
	
	Indeed, from \eqref{eq:phim} and
	\eqref{eq:discretePhi}, we have
	\begin{align*}
		&|\Phi_{m+1}(x_i)-\varphi_{m+1}(x_i)|\\
		&\quad=\big|f(x_i,U_m(x_i),Y_m(x_i),
		Z_m(x_i),W_m(x_i))\\
		&\qquad\quad
		-f(x_i,u_m(x_i),y_m(x_i),
		z_m(x_i),w_m(x_i))\big|.
	\end{align*}
	
	By the induction assumption, for sufficiently
	small $\wh$, the arguments of $f$ in the
	above expression belong to a neighborhood
	of $D_M$ in which $f$ is continuously
	differentiable. Therefore,
	\begin{align*}
		\nh{\Phi_{m+1}-\varphi_{m+1}}
		\leq{}&C\big(
		\nh{U_m-u_m}+\nh{Y_m-y_m}\\
		&+\nh{Z_m-z_m}+\nh{W_m-w_m}
		\big).
	\end{align*}
	Taking into account the induction assumption,
	we obtain
	\begin{equation*}\label{eq:Phim1-error}
		\nh{\Phi_{m+1}-\varphi_{m+1}}
		=O(\wh^8).
	\end{equation*}
	
	Proceeding in the same manner as for $m=0$,
	we have
	\begin{align*}
		U_{m+1}(x_i)-u_{m+1}(x_i)
		=L_8(G_0,x_i)
		(\Phi_{m+1}-\varphi_{m+1})
		+O(\wh^8).
	\end{align*}
	Using the first estimate in
	\eqref{eq:boundednessG} of
	Lemma~\ref{lem:boundedness}, we get
	\[
	\begin{aligned}
		\nh{U_{m+1}-u_{m+1}}
		\leq B_1\nh{\Phi_{m+1}-\varphi_{m+1}}
		+O(\wh^8)
		=O(\wh^8).
	\end{aligned}
	\]
	
	Similarly, using the second estimate in
	\eqref{eq:boundednessG}, we obtain
	\[
	\begin{aligned}
		\nh{Y_{m+1}-y_{m+1}}
		\leq B_2\nh{\Phi_{m+1}-\varphi_{m+1}}
		+O(\wh^8)
		=O(\wh^8).
	\end{aligned}
	\]
	
	Finally, using \eqref{eq:Fconsistency},
	\eqref{eq:Vconsistency} and the estimates
	\eqref{eq:boundednessFV} of
	Lemma~\ref{lem:boundedness}, as in the case
	$m=0$, we get
	\[
	\begin{aligned}
		\nh{Z_{m+1}-z_{m+1}}=O(\wh^8),\quad
		\nh{W_{m+1}-w_{m+1}}=O(\wh^8).
	\end{aligned}
	\]
	
	Thus, all the estimates in
	\eqref{eq:iteration-errors} are valid for
	$m+1$. The proposition is proved.
\end{proof}

Combining Proposition~\ref{prop:consistency} and
Theorem~\ref{thm:continuous}, we obtain the
following theorem.

\begin{theorem}\label{thm:discrete}
	Under the assumptions of
	Proposition~\ref{prop:consistency}, the
	approximate solution and its first derivative
	obtained by the discrete iterative method
	\eqref{eq:discretePhi0}--\eqref{eq:discretePhi}
	satisfy the estimates
	\begin{equation*}\label{eq:discrete-error}
		\begin{aligned}
			\nh{U_m-u}
			\leq M_0p_m+O(\wh^8),\quad
			\nh{Y_m-u'}
			\leq M_1p_m+O(\wh^8),
		\end{aligned}
	\end{equation*}
	for each fixed $m=0,1,2,\ldots$, where
	$p_m$ is defined by \eqref{eq:pm}.
\end{theorem}
\section{Numerical examples}
\label{sec:numerical}

In order to verify numerically the eighth-order
convergence of the proposed method for solving
boundary value problems for second-order nonlinear
Fredholm--Volterra integro-differential equations,
we consider several examples.

The first four examples are taken from
Agrawal et al.~\cite{Agrawal2026}, where a
superconvergent Galerkin method based on the
Kumar--Sloan technique was proposed. The fifth
example is taken from Atshan and Hamoud
\cite{Atshan2018}, who used a monotone iterative
technique. In the last example we consider a
problem in which the right-hand side of the
equation depends nonlinearly on the unknown
function, its first derivative and both integral
terms.

For several examples we verify the sufficient
conditions of Theorems~\ref{thm:existence} and
\ref{thm:continuous} for the existence and
uniqueness of the solution and the convergence
of the continuous iterative method.

The exact solutions of all the problems considered
below are known.

In the numerical experiments we use the uniform
grid \eqref{eq:grid} with $\wh=1/N$, where $N$
is the number of subintervals of $[0,1]$.

 In all examples we use the stopping criterion
 \eqref{eq:stopping} with $\varepsilon=10{-22}$.

The results of computation are reported in tables,
where $m$ is the iteration index at which the
approximate solution is obtained,
\[
E=\nh{U_m-u},\qquad
E'=\nh{Y_m-u'}
\]
are the errors of the approximate solution and
its first derivative, respectively, and
$\mathrm{Order}$ and $\mathrm{Order1}$ are the
corresponding orders of convergence computed by
the formulas
\[
\mathrm{Order}
=\frac{\log(E_1/E_2)}
{\log(\wh_1/\wh_2)},\qquad
\mathrm{Order1}
=\frac{\log(E_1'/E_2')}
{\log(\wh_1/\wh_2)}.
\]
Here $E_1$, $E_2$ and $E_1'$, $E_2'$ are the
errors of the approximate solution and its first
derivative on two successive grids with mesh sizes
$\wh_1$ and $\wh_2$, respectively, where
$\wh_1>\wh_2$.

In the examples below we consider the grids with
$N=8,16,32,64$.

For comparison, in the first four examples we
also present the errors and orders of convergence
reported in \cite{Agrawal2026} for the Galerkin
method with piecewise constant basis functions. In the tables we denote the proposed
method by $\mathrm{GR}_8$ and the Galerkin method
of \cite{Agrawal2026} by GM.

All computations are performed by MATLAB version 7.5.0 running on the Laptop Sony Vaio with Intel(R) Core(TM) i3-3120M CPU @ 2.50GHz, 4.00 GB RAM.

\subsection{Example 1}
\label{subsec:example1}

Consider the following nonlinear Volterra
integro-differential equation
(Example~1 in \cite{Agrawal2026}):
\begin{equation}\label{eq:example1}
	\left\{
	\begin{aligned}
		u''(x)&=1+\int_0^xe^{-t}u^2(t)\,dt,
		\qquad 0<x<1,\\
		u(0)&=1,\qquad u(1)=e.
	\end{aligned}
	\right.
\end{equation}

The exact solution of this problem is
\(
u(x)=e^x.
\)

In this example we have
\[
\begin{aligned}
	f(x,u,y,z,w)&=1+w,\\
	K_1(x,t)&=0,\qquad g(u)=0,\\
	K_2(x,t)&=e^{-t},\qquad h(u)=u^2.
\end{aligned}
\]

Now we verify the conditions of
Theorems~\ref{thm:existence} and
\ref{thm:continuous}.

It is easy to calculate
\[
P_1(x)=1+(e-1)x,\qquad
\ninf{P_1}=e
\]
and
\[
M_V=\max_{0\leq x\leq1}
\int_0^xe^{-t}\,dt=1-e^{-1}.
\]

Choose $M=16$. Then
\[
R_0=M_0M+\ninf{P_1}=e+2.
\]

Since $h(u)=u^2$, we can take
\[
\lambda_h=2(e+2).
\]

Besides, we have
\[
L_0=L_1=L_2=0,\qquad L_3=1.
\]

Therefore,
\[
\max_{D_M}|f(x,u,y,z,w)|
\leq1+(1-e^{-1})(e+2)^2<16
\]
and
\[
q=M_0M_VL_3\lambda_h
=\frac14(1-e^{-1})(e+2)<1.
\]

Thus, all the assumptions {\rm (H1)--(H3)}
are satisfied. Consequently, problem
\eqref{eq:example1} has a unique solution in
the class specified in
Theorem~\ref{thm:existence}, and the continuous
iterative method converges.

The errors and orders of convergence of the
proposed method compared with those of the
Galerkin method reported in
\cite[Tables~1 and 2]{Agrawal2026} are given
in Table~\ref{tab:example1}.

\begin{table}[htbp]
	\caption{The errors and orders of convergence
		of the proposed method compared with GM
		for Example~1.}
	\label{tab:example1}
	\centering
	\small
	\begin{tabular}{rrrrrr}
		\toprule
		$N$ & $m$ & $E$ & Order & $E'$ & Order1\\
		\midrule
		\multicolumn{6}{c}
		{Present method $(\mathrm{GR}_8)$}\\
		\midrule
		8 & 8 & $1.03429\mathrm{e}{-09}$ & --
		& $5.87320\mathrm{e}{-09}$ & --\\
		16 & 10 & $5.49294\mathrm{e}{-12}$ & 7.5568
		& $3.11937\mathrm{e}{-11}$ & 7.5567\\
		32 & 12 & $2.93099\mathrm{e}{-14}$ & 7.5500
		& $1.64757\mathrm{e}{-13}$ & 7.5648\\
		64 & 14 & $1.54102\mathrm{e}{-16}$ & 7.5714
		& $8.77509\mathrm{e}{-16}$ & 7.5527\\
		\midrule
		\multicolumn{6}{c}{GM \cite{Agrawal2026}}\\
		\midrule
		8 & -- & $7.25910\mathrm{e}{-04}$ & 2.0170
		& $3.58469\mathrm{e}{-03}$ & 1.9983\\
		16 & -- & $1.80060\mathrm{e}{-04}$ & 2.0113
		& $8.92115\mathrm{e}{-04}$ & 2.0065\\
		32 & -- & $4.47651\mathrm{e}{-05}$ & 2.0080
		& $2.23714\mathrm{e}{-04}$ & 1.9956\\
		64 & -- & $1.12434\mathrm{e}{-05}$ & 1.9933
		& $5.82705\mathrm{e}{-05}$ & 1.9408\\
		\bottomrule
	\end{tabular}
\end{table}

From Table~\ref{tab:example1} it is seen that
the proposed method gives highly accurate
approximations to both the solution and its first
derivative. Already for $N=8$ the errors of the
proposed method are of order $10^{-9}$, whereas
the corresponding errors of GM are of orders
$10^{-4}$ and $10^{-3}$, respectively.

The computed orders of convergence of the proposed
method for the solution and its first derivative
are approximately $7.55$ on the grids considered,
while those of GM are approximately two.

\subsection{Example 2}
\label{subsec:example2}

Consider the nonlinear Fredholm
integro-differential equation
(Example~2 in \cite{Agrawal2026})
\begin{equation*}\label{eq:example2}
	\left\{
	\begin{aligned}
		u''(x)&={}-\frac32x-\frac1{(1+x)^2}
		+\frac56
		+\int_0^1(x-t)e^{u(t)}\,dt,
		\qquad 0<x<1,\\
		u(0)&={}0,\qquad u(1)=\ln2.
	\end{aligned}
	\right.
\end{equation*}

The exact solution of the problem is
\(
u(x)=\ln(1+x).
\)

In this example
\[
\begin{aligned}
	f(x,u,y,z,w)
	&=-\frac32x-\frac1{(1+x)^2}
	+\frac56+z,\\
	K_1(x,t)&=x-t,\qquad g(u)=e^u,\\
	K_2(x,t)&=0,\qquad h(u)=0.
\end{aligned}
\]

It is easy to calculate
\[
P_1(x)=x\ln2,\qquad
M_F=\max_{0\leq x\leq1}
\int_0^1|x-t|\,dt=\frac12.
\]

Choosing $M=3$, we obtain
\[
R_0=\ln2+\frac38,\qquad
\lambda_g=e^{R_0}=2e^{3/8}.
\]

We have
\[
\max_{D_M}|f(x,u,y,z,w)|
\leq\frac{11}{12}+e^{3/8}<3.
\]

Moreover,
\[
q=M_0M_F\lambda_g
=\frac18e^{3/8}<1.
\]

Thus, all the assumptions {\rm (H1)--(H3)}
are satisfied. The uniqueness of the solution follows from
Theorem~\ref{thm:existence}.

The results of computation by the proposed
method compared with those reported in
\cite[Tables~3 and 4]{Agrawal2026} are presented
in Table~\ref{tab:example2}.

\begin{table}[htbp]
	\caption{The errors and orders of convergence
		of the proposed method compared with GM
		for Example~2.}
	\label{tab:example2}
	\centering
	\small
	\begin{tabular}{rrrrrr}
		\toprule
		$N$ & $m$ & $E$ & Order & $E'$ & Order1\\
		\midrule
		\multicolumn{6}{c}
		{Present method $(\mathrm{GR}_8)$}\\
		\midrule
		8 & 5 & $1.81413\mathrm{e}{-08}$ & --
		& $5.06075\mathrm{e}{-07}$ & --\\
		16 & 7 & $4.87805\mathrm{e}{-11}$ & 8.5388
		& $4.89068\mathrm{e}{-09}$ & 6.6932\\
		32 & 8 & $6.85459\mathrm{e}{-14}$ & 9.4750
		& $1.30573\mathrm{e}{-11}$ & 8.5490\\
		64 & 9 & $2.77556\mathrm{e}{-16}$ & 7.9481
		& $2.28706\mathrm{e}{-14}$ & 9.1571\\
		\midrule
		\multicolumn{6}{c}{GM \cite{Agrawal2026}}\\
		\midrule
		8 & -- & $1.63326\mathrm{e}{-04}$ & 2.0006
		& $6.61891\mathrm{e}{-04}$ & 1.9998\\
		16 & -- & $4.07686\mathrm{e}{-05}$ & 2.0022
		& $1.65567\mathrm{e}{-04}$ & 1.9992\\
		32 & -- & $1.01479\mathrm{e}{-05}$ & 2.0063
		& $4.14855\mathrm{e}{-05}$ & 1.9967\\
		64 & -- & $2.56372\mathrm{e}{-06}$ & 1.9849
		& $1.04652\mathrm{e}{-05}$ & 1.9870\\
		\bottomrule
	\end{tabular}
\end{table}

As can be seen from Table~\ref{tab:example2},
for $N=32$ the errors of the approximate solution
and its first derivative obtained by the proposed
method are $6.85459\times10^{-14}$ and
$1.30573\times10^{-11}$, respectively, whereas
the corresponding errors reported for GM are
$1.01479\times10^{-5}$ and
$4.14855\times10^{-5}$.
\subsection{Example 3}
\label{subsec:example3}

Consider the following nonlinear Fredholm
integro-differential equation
(Example~3 in \cite{Agrawal2026}):
\begin{equation*}\label{eq:example3}
	\left\{
	\begin{aligned}
		u''(x)
		&=2-\frac19x^{3/2}
		+\int_0^1x^{3/2}t^2u^3(t)\,dt,
		\quad 0<x<1,\\
		u(0)&=0,\qquad u(1)=1.
	\end{aligned}
	\right.
\end{equation*}

The problem has the exact solution
\(
u(x)=x^2.
\)

In this case
\[
\begin{aligned}
	f(x,u,y,z,w)&=2-\frac19x^{3/2}+z,\\
	K_1(x,t)&=x^{3/2}t^2,\qquad g(u)=u^3,\\
	K_2(x,t)&=0,\qquad h(u)=0.
\end{aligned}
\]

We have
\(
P_1(x)=x,\,
M_F=\frac13.
\)
Choosing $M=3$, we obtain
\[
R_0=\frac{11}{8},\qquad
\lambda_g=3\left(\frac{11}{8}\right)^2.
\]

Therefore,
\[
\max_{D_M}|f(x,u,y,z,w)|
\leq2+\frac13\left(\frac{11}{8}\right)^3<3
\]
and
\[
q=M_0M_F\lambda_g
=\frac{121}{512}<1.
\]

Thus, all the assumptions {\rm (H1)--(H3)}
are satisfied. The uniqueness of the solution follows from
Theorem~\ref{thm:existence}.

The numerical results of the proposed method
compared with those reported in
\cite[Tables~5 and 6]{Agrawal2026} are given
in Table~\ref{tab:example3}.

\begin{table}[htbp]
	\caption{The errors and orders of convergence
		of the proposed method compared with GM
		for Example~3.}
	\label{tab:example3}
	\centering
	\small
	\begin{tabular}{rrrrrr}
		\toprule
		$N$ & $m$ & $E$ & Order & $E'$ & Order1\\
		\midrule
		\multicolumn{6}{c}
		{Present method $(\mathrm{GR}_8)$}\\
		\midrule
		8 & 5 & $1.56965\mathrm{e}{-10}$ & --
		& $9.08369\mathrm{e}{-10}$ & --\\
		16 & 6 & $6.31593\mathrm{e}{-13}$ & 7.9572
		& $6.34026\mathrm{e}{-12}$ & 7.1626\\
		32 & 7 & $2.71605\mathrm{e}{-15}$ & 7.8613
		& $2.46310\mathrm{e}{-14}$ & 8.0079\\
		64 & 8 & $8.32145\mathrm{e}{-18}$ & 8.2836
		& $1.11022\mathrm{e}{-16}$ & 7.7935\\
		\midrule
		\multicolumn{6}{c}{GM \cite{Agrawal2026}}\\
		\midrule
		8 & -- & $1.07679\mathrm{e}{-04}$ & 1.9371
		& $6.22156\mathrm{e}{-04}$ & 1.9369\\
		16 & -- & $2.72037\mathrm{e}{-05}$ & 1.9849
		& $1.57256\mathrm{e}{-04}$ & 1.9842\\
		32 & -- & $6.80672\mathrm{e}{-06}$ & 1.9988
		& $3.94248\mathrm{e}{-05}$ & 1.9959\\
		64 & -- & $1.69003\mathrm{e}{-06}$ & 2.0099
		& $9.86579\mathrm{e}{-06}$ & 1.9986\\
		\bottomrule
	\end{tabular}
\end{table}

\subsection{Example 4}
\label{subsec:example4}

Now we consider a nonlinear integro-differential
equation containing both Fredholm and Volterra
integrals (Example~4 in \cite{Agrawal2026}):
\begin{equation*}\label{eq:example4}
	\left\{
	\begin{aligned}
		u''(x)={}&F(x)
		+\int_0^1
		\sin^2\left(\frac{\pi x}{2}\right)
		\cos\left(\frac{\pi t}{2}\right)
		u^3(t)\,dt\\
		&+\int_0^x
		\sin\left(\frac{\pi x}{2}\right)
		\cos\left(\frac{\pi t}{2}\right)
		u^2(t)\,dt,
		\quad 0<x<1,\\
		u(0)={}&0,\qquad u(1)=1,
	\end{aligned}
	\right.
\end{equation*}
where
\begin{equation*}\label{eq:source4}
	\begin{aligned}
		F(x)={}-\frac{\pi^2}{4}
		\sin\left(\frac{\pi x}{2}\right)
		-\frac{2}{3\pi}
		\sin^4\left(\frac{\pi x}{2}\right)
		-\frac{1}{2\pi}
		\sin^2\left(\frac{\pi x}{2}\right).
	\end{aligned}
\end{equation*}

The exact solution of the problem is
\(
u(x)=\sin\left(\frac{\pi x}{2}\right).
\)

In this example
\[
f(x,u,y,z,w)=F(x)+z+w,
\]
\[
K_1(x,t)=
\sin^2\left(\frac{\pi x}{2}\right)
\cos\left(\frac{\pi t}{2}\right),
\qquad g(u)=u^3,
\]
\[
K_2(x,t)=
\sin\left(\frac{\pi x}{2}\right)
\cos\left(\frac{\pi t}{2}\right),
\qquad h(u)=u^2.
\]

The errors and orders of convergence of the
proposed method and those reported in
\cite[Tables~7 and 8]{Agrawal2026} are presented
in Table~\ref{tab:example4}.

\begin{table}[htbp]
	\caption{The errors and orders of convergence
		of the proposed method compared with GM
		for Example~4.}
	\label{tab:example4}
	\centering
	\small
	\begin{tabular}{rrrrrr}
		\toprule
		$N$ & $m$ & $E$ & Order & $E'$ & Order1\\
		\midrule
		\multicolumn{6}{c}
		{Present method $(\mathrm{GR}_8)$}\\
		\midrule
		8 & 7 & $1.10834\mathrm{e}{-07}$ & --
		& $5.34729\mathrm{e}{-07}$ & --\\
		16 & 9 & $1.29761\mathrm{e}{-10}$ & 9.7383
		& $6.15419\mathrm{e}{-10}$ & 9.7630\\
		32 & 11 & $8.63754\mathrm{e}{-14}$ & 10.5529
		& $4.19316\mathrm{e}{-13}$ & 10.5193\\
		64 & 13 & $3.33067\mathrm{e}{-16}$ & 8.0187
		& $5.40273\mathrm{e}{-16}$ & 9.6001\\
		\midrule
		\multicolumn{6}{c}{GM \cite{Agrawal2026}}\\
		\midrule
		8 & -- & $2.31212\mathrm{e}{-04}$ & 1.9946
		& $1.10037\mathrm{e}{-03}$ & 2.0038\\
		16 & -- & $5.67389\mathrm{e}{-05}$ & 2.0268
		& $2.69230\mathrm{e}{-04}$ & 2.0311\\
		32 & -- & $1.35163\mathrm{e}{-05}$ & 2.0696
		& $6.24934\mathrm{e}{-05}$ & 2.1071\\
		64 & -- & $3.59763\mathrm{e}{-06}$ & 1.9096
		& $1.55253\mathrm{e}{-05}$ & 2.0091\\
		\bottomrule
	\end{tabular}
\end{table}

It is seen from Table~\ref{tab:example4} that
the proposed method also gives highly accurate
results in the case where both nonlinear Fredholm
and Volterra integral terms are present in the
equation.

In particular, for $N=32$ the errors of the
approximate solution and its first derivative
are $8.63754\times10^{-14}$ and
$4.19316\times10^{-13}$, respectively, whereas
both corresponding errors of GM are of order
$10^{-5}$.

In order to facilitate the comparison of the
accuracy of the proposed method and the Galerkin
method of \cite{Agrawal2026}, in
Table~\ref{tab:comparison} we summarize the
errors of the approximate solutions and their
first derivatives for Examples~1--4 in the
case $N=32$.

\begin{table}[htbp]
	\caption{Comparison of the errors of the
		proposed method and GM for Examples~1--4
		with $N=32$.}
	\label{tab:comparison}
	\centering
	\small
	\setlength{\tabcolsep}{4pt}
	\begin{tabular}{crrrr}
		\toprule
		& \multicolumn{2}{c}{$E$}
		& \multicolumn{2}{c}{$E'$}\\
		\cmidrule(lr){2-3}
		\cmidrule(lr){4-5}
		Example & $\mathrm{GR}_8$ & GM
		& $\mathrm{GR}_8$ & GM\\
		\midrule
		1 & $2.93099\mathrm{e}{-14}$
		& $4.47651\mathrm{e}{-05}$
		& $1.64757\mathrm{e}{-13}$
		& $2.23714\mathrm{e}{-04}$\\
		2 & $6.85459\mathrm{e}{-14}$
		& $1.01479\mathrm{e}{-05}$
		& $1.30573\mathrm{e}{-11}$
		& $4.14855\mathrm{e}{-05}$\\
		3 & $2.71605\mathrm{e}{-15}$
		& $6.80672\mathrm{e}{-06}$
		& $2.46310\mathrm{e}{-14}$
		& $3.94248\mathrm{e}{-05}$\\
		4 & $8.63754\mathrm{e}{-14}$
		& $1.35163\mathrm{e}{-05}$
		& $4.19316\mathrm{e}{-13}$
		& $6.24934\mathrm{e}{-05}$\\
		\bottomrule
	\end{tabular}
\end{table}
\subsection{Example 5}
\label{subsec:example5}
Consider the following nonlinear Volterra
integro-differential equation
(Example~3.1 in \cite{Atshan2018}):
\begin{equation*}
	\left\{
	\begin{aligned}
		u''(x)&=-F(x)
		-\int_0^x(x-t)^2e^{-u(t)}\,dt,
		\quad 0<x<1,\\
		u(0)&=0,\qquad u(1)=0,
	\end{aligned}
	\right.
\end{equation*}
where
\begin{equation*}
	\begin{aligned}
		F(x)&=\frac{e^{-x-\frac14}}{8}\Bigg[
		e^{x+\frac14}(18-8x)
		+e^{x^2+\frac14}(4x-2)\\
		&+e^x\sqrt{\pi}\big(4(x-1)x-1\big)
		\erfi\left(\frac12-x\right)
		-e^x\sqrt{\pi}\big(4(x-1)x-1\big)
		\erfi\left(\frac12\right)
		\Bigg].
	\end{aligned}
\end{equation*}
Here $\erfi(x)$ is the imaginary error function
defined by
\(
\erfi(x)=\frac{2}{\sqrt{\pi}}
\int_0^xe^{t^2}\,dt.
\)

The exact solution of the problem is
\(
u(x)=x-x^2.
\)

In this example we have
\[
\begin{aligned}
	f(x,u,y,z,w)&=-F(x)-w,\\
	K_1(x,t)&=0,\qquad g(u)=0,\\
	K_2(x,t)&=(x-t)^2,\qquad h(u)=e^{-u}.
\end{aligned}
\]

It is easy to calculate
\[
P_1(x)=0,\qquad
M_V=\max_{0\leq x\leq1}
\int_0^x(x-t)^2\,dt=\frac13.
\]

Choosing $M=3$, we obtain
\(
R_0=\frac38,\,
\lambda_h=e^{3/8}.
\)

Since
\begin{equation*}
	F(x)=2-\int_0^x(x-t)^2e^{t^2-t}\,dt
\end{equation*}
and $0<e^{t^2-t}\leq1$ for $0\leq t\leq1$,
we have
\[
\frac53\leq F(x)\leq2.
\]

Therefore,
\[
\max_{D_M}|f(x,u,y,z,w)|
\leq2+\frac13e^{3/8}<3
\]
and
\[
q=M_0M_V\lambda_h
=\frac{e^{3/8}}{24}<1.
\]

Thus, all the assumptions {\rm (H1)--(H3)}
are satisfied. The uniqueness of the solution follows from
Theorem~\ref{thm:existence}.

The errors and orders of convergence of the
proposed method are presented in
Table~\ref{tab:example5}.

\begin{table}[htbp]
	\caption{The errors and orders of convergence
		of the proposed method for Example~5.}
	\label{tab:example5}
	\centering
	\small
	\begin{tabular}{rrrrrr}
		\toprule
		$N$ & $m$ & $E$ & Order & $E'$ & Order1\\
		\midrule
		8 & 5 & $5.50931\mathrm{e}{-09}$ & --
		& $3.35655\mathrm{e}{-08}$ & --\\
		16 & 6 & $3.55236\mathrm{e}{-11}$ & 7.2770
		& $1.66047\mathrm{e}{-10}$ & 7.6592\\
		32 & 6 & $7.61283\mathrm{e}{-14}$ & 8.8661
		& $4.08994\mathrm{e}{-13}$ & 8.6653\\
		64 & 7 & $5.52165\mathrm{e}{-17}$ & 10.4291
		& $2.28565\mathrm{e}{-16}$ & 10.8053\\
		\bottomrule
	\end{tabular}
\end{table}
\subsection{Example 6}
\label{subsec:example6}

In all the preceding examples the integral terms
enter the right-hand side of the differential
equation linearly and the latter does not depend
on the first derivative of the unknown function.

In order to demonstrate the applicability of
the proposed method to a more general nonlinear
problem of the form \eqref{eq:problem}, we
consider the following example:
\begin{equation*}\label{eq:example6}
	\left\{
	\begin{aligned}
		u''(x)={}&F(x)+\frac1{10}u(x)u'(x)\\
		&+\frac1{10}\left[
		z^2(x)+w^2(x)+z(x)w(x)
		\right],
		\quad 0<x<1,\\
		u(0)={}&0,\qquad u(1)=0,
	\end{aligned}
	\right.
\end{equation*}
where
\begin{equation*}\label{eq:example6zw}
	\begin{aligned}
		z(x)=\int_0^1(1+xt)u^2(t)\,dt,\quad
		w(x)=\int_0^x(x-t)u^3(t)\,dt.
	\end{aligned}
\end{equation*}

The function $F(x)$ is chosen in the form
\begin{equation*}\label{eq:source6}
	\begin{aligned}
		F(x)={}&-2-\frac1{10}x(1-x)(1-2x)\\
		&-\frac1{10}\left[
		Z^2(x)+W^2(x)+Z(x)W(x)
		\right],
	\end{aligned}
\end{equation*}
where
\begin{equation*}\label{eq:example6ZW}
	\begin{aligned}
		Z(x)=\frac1{30}+\frac{x}{60},\quad
		W(x)=\frac{x^5}{20}-\frac{x^6}{10}
		+\frac{x^7}{14}-\frac{x^8}{56}.
	\end{aligned}
\end{equation*}

The exact solution of the problem is
\(
u(x)=x(1-x).
\)

For this problem we have
\[
\begin{aligned}
	f(x,u,y,z,w)
	&=F(x)+\frac1{10}(uy+z^2+w^2+zw),\\
	K_1(x,t)&=1+xt,\qquad g(u)=u^2,\\
	K_2(x,t)&=x-t,\qquad h(u)=u^3.
\end{aligned}
\]

Now we verify the assumptions {\rm (H1)--(H3)}.

It is easy to calculate
\[
P_1(x)=0,\qquad
M_F=\frac32,\qquad M_V=\frac12.
\]

Choosing $M=3$, we obtain
\[
R_0=\frac38,\qquad R_1=\frac32,
\]
\[
R_F=\frac32\left(\frac38\right)^2
=\frac{27}{128},\qquad
R_V=\frac12\left(\frac38\right)^3
=\frac{27}{1024}.
\]

The Lipschitz constants of the functions $g(u)$
and $h(u)$ can be taken as
\[
\lambda_g=2R_0=\frac34,\qquad
\lambda_h=3R_0^2=\frac{27}{64}.
\]

For the function $f(x,u,y,z,w)$ in the domain
$D_M$, we can take
\[
\begin{aligned}
	L_0&=\frac{R_1}{10},&
	L_1&=\frac{R_0}{10},\\
	L_2&=\frac{2R_F+R_V}{10},&
	L_3&=\frac{2R_V+R_F}{10}.
\end{aligned}
\]

Therefore,
\begin{align*}
	q=M_0L_0+M_1L_1
	+M_0M_FL_2\lambda_g
	+M_0M_VL_3\lambda_h
	<0.045<1.
\end{align*}

Besides, since
\[
0\leq Z(x)\leq\frac1{20},\qquad
0\leq W(x)\leq\frac1{280},
\]
we have
\[
\ninf{F}
\leq2+\frac1{40}
+\frac1{10}\left[
\frac1{400}+\frac1{280^2}
+\frac1{5600}
\right]<2.026.
\]

Consequently,
\begin{align*}
	\max_{D_M}|f(x,u,y,z,w)|
	\leq\ninf{F}
	+\frac1{10}
	\left(R_0R_1+R_F^2+R_V^2+R_FR_V\right)
	<3.
\end{align*}

Thus, all the assumptions {\rm (H1)--(H3)}
are satisfied. The uniqueness of the solution follows from
Theorem~\ref{thm:existence}.

\begin{table}[htbp]
	\caption{The errors and orders of convergence
		of the proposed method for Example~6.}
	\label{tab:example6}
	\centering
	\small
	\begin{tabular}{rrrrrr}
		\toprule
		$N$ & $m$ & $E$ & Order & $E'$ & Order1\\
		\midrule
		8 & 4 & $1.5463\mathrm{e}{-11}$ & --
		& $5.6413\mathrm{e}{-11}$ & --\\
		16 & 5 & $3.8200\mathrm{e}{-14}$ & 8.6610
		& $2.4248\mathrm{e}{-13}$ & 7.8620\\
		32 & 6 & $1.7762\mathrm{e}{-16}$ & 7.7486
		& $7.1893\mathrm{e}{-16}$ & 8.3978\\
		64 & 7 & $4.5643\mathrm{e}{-19}$ & 8.6042
		& $2.8162\mathrm{e}{-18}$ & 7.9960\\
		\bottomrule
	\end{tabular}
\end{table}


\section{Conclusions}
\label{sec:conclusions}

In this paper we have developed an eighth-order
numerical method for solving second-order nonlinear
Fredholm--Volterra integro-differential equations
with Dirichlet boundary conditions.

The problem under consideration allows the right-hand
side of the differential equation to depend
nonlinearly on the unknown function, its first
derivative and two integral terms of Fredholm and
Volterra types.

By using the Green function of the associated linear
boundary value problem, we have reduced the original
problem to a fixed-point equation for the second
derivative of the unknown function. Sufficient
conditions for the existence and uniqueness of a
solution and the convergence of the continuous
iterative method have been established.

The discrete iterative method has been constructed
by applying corrected Euler--Maclaurin quadrature
formulas to the Green-function, Fredholm and Volterra
integrals. The correction terms take into account
the discontinuity of the derivative of the Green
function and the variable upper limit of the Volterra
integral.

Furthermore, by studying the discrete nonlinear
operator directly, we have obtained error estimates
for the approximate solution and its first derivative. These estimates
provide a distinction between the iteration error
and the discretization error.

The numerical results for the test problems
demonstrate the high accuracy of the proposed method
for both the solution and its first derivative.
For the common examples, the reported errors are
considerably smaller than those obtained by the
piecewise constant Galerkin implementation considered
in \cite{Agrawal2026}.

The approach developed in this paper can be extended
to other classes of nonlinear integro-differential
equations with more general linear boundary conditions.
The construction of high-order numerical methods for
problems with weakly singular kernels and problems
of higher differential orders will be the subject
of further investigations.

\section*{Declarations}

- Ethical Approval: Not applicable.\\
- Availability of supporting data: Not applicable.  \\
- Competing interests: The authors declare no competing interest.\\
- Funding: 
This research was partially funded by the TNU -- University of Sciences under the project code: CS2026-TN06-03.\\
- Authors' contributions: Quang A Dang suggested the problem. Quang A Dang, Thanh Huong Nguyen, and Thi Thu Ha Nguyen wrote the main manuscript text. Vinh Quang Vu prepared the numerical results. All authors reviewed the manuscript.\\


\end{document}